\documentclass[11pt,a4paper]{amsart}
\usepackage{cmap}
\usepackage[T5]{fontenc}
\usepackage[utf8]{inputenc}
\usepackage{lmodern}
\usepackage[english]{babel}
\usepackage{amsmath,amssymb,amsthm}
\usepackage{mathpazo}
\input{glyphtounicode}
\usepackage[top=25mm,bottom=26mm,left=25mm,right=25mm]{geometry}
\usepackage{microtype,enumitem,booktabs,array,needspace,placeins}
\SetProtrusion{encoding=T5,family=lmtt}{}
\usepackage{fancyhdr}
\usepackage{xurl}
\usepackage[hidelinks,unicode,pdfencoding=auto]{hyperref}
\usepackage{xcolor}

\hypersetup{
 pdftitle={Cyclotomic factors and residue equidistribution of principal-character Fekete polynomials},
 pdfauthor={Tung T. Nguyen; Nguyễn Duy Tân; Nguyễn Nhất Huy; Phạm Anh Tú},
 pdfsubject={Fekete polynomials, character support, cyclotomic factors}}
\allowdisplaybreaks[1]
\setlist[enumerate]{label=\textup{(\roman*)},leftmargin=2.5em,itemsep=3pt,topsep=5pt}

\newtheorem{theorem}{Theorem}[section]
\newtheorem{proposition}[theorem]{Proposition}
\newtheorem{lemma}[theorem]{Lemma}
\newtheorem{corollary}[theorem]{Corollary}
\theoremstyle{definition}
\newtheorem{definition}[theorem]{Definition}
\newtheorem{example}[theorem]{Example}
\theoremstyle{remark}
\newtheorem{remark}[theorem]{Remark}
\numberwithin{equation}{section}
\newcommand{\Q}{\mathbb Q}
\newcommand{\C}{\mathbb C}
\newcommand{\Z}{\mathbb Z}
\newcommand{\one}{\mathbf1}

\newcommand{\wh}{\widehat}
\newcommand{\rad}{\operatorname{rad}}
\newcommand{\ord}{\operatorname{ord}}

\newcommand{\NN}{\mathcal N}

\newcommand{\thmref}[1]{Theorem~\ref{#1}}
\newcommand{\propref}[1]{Proposition~\ref{#1}}
\newcommand{\lemref}[1]{Lemma~\ref{#1}}
\newcommand{\corref}[1]{Corollary~\ref{#1}}

\title{Character supports of Fekete vectors and \\  criteria for
cyclotomic divisibility in Fekete polynomials}

\author{Nguyễn Nhất Huy}
\address{School of Mathematics and Computer Science,
Hanoi National University of Education,
136 Xuan Thuy Road, Hanoi, Vietnam}
\email{nhathuya1k49c3pbc@gmail.com}

\author{Tung T. Nguyen}
\address{Department of Mathematics, Elmhurst University, Illinois, USA}
\email{tung.nguyen@elmhurst.edu}

\author{Nguyễn Duy Tân}
\address{Faculty of Mathematics and Informatics,
Hanoi University of Science and Technology,
1 Dai Co Viet Road, Hanoi, Vietnam}
\email{tan.nguyenduy@hust.edu.vn}

\author{Phạm Anh Tú}
\address{Faculty of Mathematics and Informatics,
Hanoi University of Science and Technology,
1 Dai Co Viet Road, Hanoi, Vietnam}
\email{phamtu08062006@gmail.com}

\thanks{TTN is partially supported by a Research Grant at Elmhurst University.
NDT is partially supported by the Vietnam National Foundation for Science and Technology
Development (NAFOSTED) under grant number 101.04-2023.21. We thank the Vietnam Institute for Advanced Studies in Mathematics for their support. }

\begin{document}
\maketitle\thispagestyle{plain}
\begin{abstract}
In recent work, Chidambaram, Mináč, Nguyen, and Tân introduced the Fekete
polynomials associated with principal Dirichlet characters. More precisely,
for a positive integer $n$, they defined the $n$-th Fekete polynomial as 
$F_n(x)=\sum_{\substack{1\le a<n\\(a,n)=1}}x^a.$
In that work, they identified a large family of cyclotomic factors of $F_n$, leaving open the problem of classifying all such factors. In this work, following an approach of Hyde, we revisit this problem from the viewpoint of Galois modules and character theory. More precisely, we give a necessary and sufficient criterion for $\Phi_m\mid F_n$ when $n>1$ is squarefree, $m>1$, and $m\nmid n$. The criterion takes the form of a covering condition on odd Dirichlet characters, with explicit restrictions on their conductors when $(m,n)>1$.  The key insight is the introduction of certain Fekete vectors and the calculations of their  character supports via special values of $L$-functions.  When $n$ is odd, squarefree and has at most three distinct prime factors, our method gives unconditional classifications of the cyclotomic factors of $F_n$. Under the same assumptions on $m$ and $n$, we show that $\Phi_m\mid F_n$ is equivalent to equidistribution among the admissible residue classes modulo $m$ if $(m,n)=1$ or if $n$ is odd and has at most three prime factors. This answers a question of Chidambaram, Mináč, Nguyen, and Tân
affirmatively in these cases. Furthermore, for each $k\ge 4$, we show that there are infinitely many odd squarefree $n$ with exactly $k$ prime factors
for which $\Phi_{63}\mid F_n$ and equidistribution modulo $63$ fails, which gives a family of counterexamples to their equidistribution conjecture.
\end{abstract}
\medskip
\noindent\textbf{2020 Mathematics Subject Classification.} Primary 11C08; Secondary 11R18, 20K01.
\par\smallskip
\noindent\textbf{Key words and phrases.} Fekete polynomials, cyclotomic factors, Dirichlet characters, conductors, residue equidistributions.
\maketitle
\section{Introduction}\label{sec:intro}
Let $n$ be a positive integer and let $\chi\colon(\Z/n)^\times\to\C^\times$
be a Dirichlet character. We extend $\chi$ to $\Z/n$ by setting it equal
to zero on the nonunits. We can then associate with $\chi$ the Fekete
polynomial
\[
F_\chi(x)=\sum_{a=0}^{n-1}\chi(a)x^a.
\]

Fekete polynomials have a rich history in mathematics. These polynomials are named after
Michael Fekete, who used them to relate the real zeros of Fekete polynomials
associated with quadratic characters to those of the corresponding
Dirichlet $L$-functions, a connection relevant to the study of Siegel zeros. They also
appear in Gauss's sixth proof of the quadratic reciprocity law
(see \cite[Section~10.3]{lemmermeyer}). 

In recent work, we studied the arithmetic of Fekete polynomials associated
with primitive quadratic and principal Dirichlet characters
\cite{CMNT25,MTT3,MTT4}. We showed that these polynomials have several interesting
arithmetic and Galois-theoretic properties. In \cite{N26}, we also showed
that the Fekete polynomials associated with principal Dirichlet characters
have striking similarities with a different class of polynomials known
as necklace polynomials (\cite{Hyde22}). In the same article, we put both families into
a common framework of rational necklace functions. Using the arithmetic
of the Mahler algebra, we described various cyclotomic factors of these
functions. In particular, our results recover several results of
\cite{Hyde22} and \cite{CMNT25}.

Let us recall that, for $n>1$, the Fekete polynomial associated with
the principal Dirichlet character modulo $n$ is
\begin{equation}\label{eq:def-F}
 F_n(x)=\sum_{\substack{1\le a<n\\(a,n)=1}}x^a.
\end{equation}
In this paper, we study the cyclotomic factors of $F_n$ using Galois
modules and the character theory of finite abelian groups. We remark that Hyde used
this approach to study the classical necklace polynomials
\cite{Hyde22}. More specifically, by decomposing certain
Galois modules into character eigenspaces and using the nonvanishing
of certain Dirichlet $L$-values, we are able to determine  precisely which components are
nonzero. This allows us to give partial answers to several questions
and conjectures raised in \cite{CMNT25}.

We give a short summary of our main results below and refer the reader
to the main text for the precise statements. We write $\mu$ for the
Möbius function, $\varphi$ for Euler's totient function, $\rad(n)$ for
the product of the distinct prime divisors of $n$, and $\omega(n)$
for their number.

Chidambaram, Mináč, Nguyen, and Tân give a list of cyclotomic factors
of $F_n$ when $n=pq$ is a product of two distinct odd primes
\cite[Proposition~3.1]{CMNT25}. They prove that this list is complete
under their equidistribution conjecture
\cite[Theorem~3.2]{CMNT25}. Our first result shows that the list is
complete unconditionally.
\begin{theorem}\label{thm:main-pq}
Let $p>q$ be distinct odd primes and $m>1$. Then
\begin{equation}\label{eq:main-pq}
 \Phi_m\mid F_{pq}\quad\Longleftrightarrow\quad
 \begin{cases}
 m\mid q-1,\quad\text{or}\\
 m\mid p-1\ \text{and}\ m\ne q,\quad\text{or}\\
 m\mid\gcd(p+q,pq+1).
 \end{cases}
\end{equation}
\end{theorem}

Next, when $n$ is a product of three distinct odd primes, we can also give a complete classification of their cyclotomic factors. 

\begin{theorem}\label{thm:main-pqr}
Let $n=pqr$, where $p,q,r$ are distinct odd primes, and let $m>1$.
Then $\Phi_m\mid F_n$ if and only if $m\nmid n$ and, after a
permutation of $p,q,r$, at least one of the following conditions holds:
\begin{enumerate}
\item $p\equiv1\pmod m$;
\item $p+q\equiv pq+1\equiv0\pmod m$;
\item $p^2\equiv q^2\equiv r^2\equiv1\pmod m$ and $pqr\equiv1\pmod m$;
\item $q^4\equiv1\pmod m$, $p\equiv-q^2\pmod m$, and either $r\equiv-q\pmod m$ or $qr\equiv-1\pmod m$;
\item $m=20$, $p=5$, $q\equiv11\pmod{20}$, and $r\equiv3$ or $7\pmod{20}$;
\item $m=24$, $p=3$, and the residues of $q,r$ modulo $24$ are two distinct elements of $\{5,7,13\}$.
\end{enumerate}
\end{theorem}

For squarefree $n>1$ and $m>1$ with $m\nmid n$, we define
\begin{equation}\label{eq:admissible}
 \begin{aligned}
 g&=(m,n),\quad S_{m,g}=\{0\le a<m:(a,g)=1\},\\
 C_{n,m}(a)&=\#\{1\le b<n:(b,n)=1,\ b\equiv a\pmod m\}.
 \end{aligned}
\end{equation}
We call the residue classes in \(S_{m,g}\) admissible. We say that the reduced residues modulo \(n\) are \emph{equidistributed modulo \(m\)} if \(C_{n,m}(a)\) is constant on \(S_{m,g}\). We remark that the constant equals
\begin{equation}\label{eq:uniform-constant}
 \frac{\varphi(n)}{|S_{m,g}|}=\frac{\varphi(n)g}{m\varphi(g)}.
\end{equation}
By~\cite[Proposition~2.9]{CMNT25}, equidistribution implies that
$\Phi_m\mid F_n$. Conjecture~2.11 of that paper proposes the converse.
For even indices, the converse fails at $n=6$: $F_6=x\Phi_8$; see~\cite[Example~2.5]{CMNT25} for the factorization. We prove the converse in some cases. More specifically, we show that under some conditions on $m$ and $n$, the equidistribution property holds. 

\begin{theorem}\label{thm:main-uniform}
Let $n>1$ be squarefree and $m>1$ with $m\nmid n$. The following
conditions are equivalent if either $(m,n)=1$, or $n$ is odd and has
at most three prime factors:
\begin{enumerate}
\item $\Phi_m\mid F_n$;
\item the reduced residues modulo $n$ are equidistributed modulo $m$.
\end{enumerate}
In the coprime case, these conditions imply $m\mid\varphi(n)$.
\end{theorem}

We remark that the restriction on the number of odd prime factors cannot be removed. In fact, we have the following family of counterexamples. 
\begin{theorem}\label{thm:main-counter}
Let $a,b,c$ be distinct primes satisfying
\[
 a\equiv4,\quad b\equiv25,\quad c\equiv37\pmod{63},
\]
and put $n=3abc$. Then $\Phi_{63}\mid F_n$, but the reduced residues
modulo $n$ are not equidistributed modulo $63$. There are infinitely
many such odd squarefree integers $n$.
\end{theorem}

The construction extends to every prescribed number $k\ge4$ of prime factors.
\begin{corollary}\label{cor:many-primes-counter}
For every integer $k\ge4$, there are infinitely many odd squarefree
integers $n$ with $\omega(n)=k$ such that $\Phi_{63}\mid F_n$, but
the reduced residues modulo $n$ are not equidistributed modulo $63$.
\end{corollary}

For example, $n=3\cdot37\cdot67\cdot151=1\,122\,987$ gives a
four-prime counterexample; a polynomial certificate is given in
Section~\ref{sec:counter}.

\subsection{An overview of the strategy and organization of the paper}
Before proceeding, we briefly introduce some notions and
tools used throughout the paper. For $m>1$, let
$\zeta_m=e^{2\pi i/m}$, $U_m=(\Z/m\Z)^\times$ be the Galois group of $\Q(\zeta_m)/\Q$. Let 
$\wh U_m=\operatorname{Hom}(U_m,\C^\times)$ be the
character group of $U_m$. For each $a\in U_m$, we write $[a]$
for the Galois action defined by
$[a]\zeta_m=\zeta_m^a$. In particular, for a rational
function $f\in\Q(x)$ defined at $\zeta_m$, we can formally define
$[a]f(\zeta_m)=f(\zeta_m^a)$.

We note that the Galois action extends naturally to the complexified
Galois module $V_m=\C\otimes_{\Q}\Q(\zeta_m)$. More specifically, an element
$T=\sum_{a\in U_m}c_a[a]\in\C[U_m]$ acts on
$v\in V_m$ by
\[
 Tv=\sum_{a\in U_m}c_a[a]v.
\]
We are particularly interested
in operators of the form $1-[a]$, where $1=[1]$
denotes the identity operator. 

Since $U_m$ is a finite abelian group, the module
$V_m$ decomposes into simultaneous character eigenspaces.
For $v\in V_m$, write $v=\sum_{\chi\in\wh U_m}v_\chi$,
where $v_\chi$ is the component corresponding to $\chi$. We can see that $[a]v_\chi=\chi(a)v_\chi$. Consequently 
\[
 (1-[a])v_\chi=(1-\chi(a))v_\chi,\qquad
 \prod_{j=1}^r(1-[a_j])v_\chi
 =\prod_{j=1}^r(1-\chi(a_j))v_\chi.
\]
We define the \emph{character support} of $v$ by
\[
 \Sigma_v=\{\chi\in\wh U_m:v_\chi\ne0\}.
\]
The key property here is that the character support records precisely the nonzero character components of $v$. Consequently, we can reduce the study of cyclotomic factor to the character support calculation for appropriate Fekete vectors.

Let us provide a quick overview of our approach. More specifically, our method starts with the identity

\begin{equation}\label{eq:rational-F}
 \frac{F_n(x)}{1-x^n}=\sum_{d\mid n}\mu(d)\frac{x^d}{1-x^d}.
\end{equation}
When $(m,n)=1$, evaluating at $\zeta_m$ gives
$\prod_{p\mid n}(1-[p])v_m$ on the right, where
$v_m=\zeta_m/(1-\zeta_m)$ is called the $m$-th Fekete vector and $[p]\zeta_m=\zeta_m^p$. As explained above, at least in the case where $\gcd(m,n)=1$, the question of whether $\Phi_m$ is a factor of $F_n$  is closely related to the problem of finding the character support of $v_m.$

We determine the support of $v_m$ in Section~\ref{sec:support} and
extend the criterion to $(m,n)>1$ in Section~\ref{sec:lowering}.  In Section~\ref{sec:support}, we will use these results on the support of $v_m$ to show that in the case $\gcd(m,n)=1$, $\Phi_m$ is factor of $F_n$ if and only if for each
the odd characters of $(\Z/m)^{\times}$,  we have  $\chi(p)=1$, for some prime divisor $p$ of $n$. We then use this covering property to give the classifications of the cyclotomic factors of $F_n$ when $n$ is a product of two or three distinct odd primes. This is done in Section~\ref{sec:classifications}. These classifications are subsequently used to establish the equidistribution results in Section~\ref{sec:equid}. Finally, the Appendix~\ref{app:even} provides a some natural generalization of our approach to rational functions with even symmetry.

\section{Character support of Fekete vector in the coprime case}\label{sec:support}
In this section, we introduce certain relevant Fekete vectors. Using character theory, we  explain how to reduce the problem of finding cyclotomic factors of $F_n$ to the determination of the supports for these vectors. 
\subsection{Characters and cyclotomic evaluation}
Let $G$ be a finite abelian group, written multiplicatively, and let
$\wh G=\operatorname{Hom}(G,\C^\times)$. Write $\one$ for its trivial
character. For $\chi\in\wh G$, put
\begin{equation}\label{eq:idempotent}
 e_\chi=\frac1{|G|}\sum_{a\in G}\overline{\chi(a)}[a]\in\C[G].
\end{equation}
Orthogonality gives $1=\sum_\chi e_\chi$, $e_\chi e_\psi=0$ for
$\chi\ne\psi$, and $[a]e_\chi=\chi(a)e_\chi$. Thus every $\C[G]$-module
$V$ decomposes as $V=\bigoplus_\chi e_\chi V$.
\begin{definition}
For $v\in V$, its \emph{character support} is
$\Sigma_v=\{\chi:e_\chi v\ne0\}$. For $a\in G$ and $A\le G$, we define
\[
 H_a=\{\chi\in\wh G:\chi(a)=1\},\quad
 A^\perp=\{\chi\in\wh G:\chi|_A=1\}.
\]
In particular, $H_a=\langle a\rangle^\perp$.
\end{definition}
The sets $H_a$ are called hyperplanes in~\cite{Hyde22}. 
The following lemma is the elementary diagonalization underlying
\cite[Theorem~2.5]{Hyde22}; we state it for an arbitrary finite
abelian group.
\begin{lemma}\label{lem:operator}
For $a_1,\ldots,a_r\in G$ and $v\in V$,
\begin{equation}\label{eq:operator}
 \prod_{i=1}^r(1-[a_i])v=0
 \quad\Longleftrightarrow\quad
 \Sigma_v\subseteq\bigcup_{i=1}^rH_{a_i}.
\end{equation}
For $r=0$, the product is the identity and the union is empty.
\end{lemma}
\begin{proof}
The $\chi$-component on the left is
$\prod_i(1-\chi(a_i))e_\chi v$, proving the assertion.
\end{proof}

For $m\ge2$, fix $\zeta_m=e^{2\pi i/m}$, we define
$U_m=(\Z/m\Z)^\times$, $\mathbb K_m=\Q(\zeta_m)$ and
$V_m=\C\otimes_{\Q}\mathbb K_m$. The group $U_m$ acts by
$[a](z\otimes x)=z\otimes\sigma_a(x)$, where
$\sigma_a(\zeta_m)=\zeta_m^a$. We embed $\mathbb K_m$ into $V_m$ by
$x\mapsto1\otimes x$. 
\begin{lemma}\label{lem:evaluation}
The map
\[
 \Theta_m:V_m\longrightarrow\prod_{b\in U_m}\C,
 \quad z\otimes x\longmapsto(z\sigma_b(x))_b
\]
is an isomorphism. Its coordinate $\rho_m$ at $b=1$ is injective on
each $e_\chi V_m$. In particular, for $x\in\mathbb K_m$,
\begin{equation}\label{eq:evaluation}
 \rho_m(e_\chi x)=\frac1{\varphi(m)}\sum_{a\in U_m}\overline{\chi(a)}\sigma_a(x),
 \end{equation}
 and 
 \[ e_\chi x=0\Longleftrightarrow\rho_m(e_\chi x)=0. \]
\end{lemma}
\begin{proof}
Factor $\Phi_m$ into distinct linear factors over $\C$ to obtain the
isomorphism. If $u\in e_\chi V_m$ and $\Theta_m(u)=(u_b)_b$, then
$[a]u=\chi(a)u$ implies $u_a=\chi(a)u_1$. Hence $u_1=0$ forces $u=0$.
The formula follows from \eqref{eq:idempotent}.
\end{proof}

\subsection{Exact character supports of Fekete vectors}
In this section, we provide the necessary and sufficient conditions for $\Phi_m$ to be a factor of $F_n$ when $\gcd(m,n)=1$. We first show that we can restrict ourselves to the case where $n$ is squarefree. 

\begin{proposition}\label{prop:rational}
Identity~\eqref{eq:rational-F} holds for every $n>1$. If $n_0=\rad(n)$,
then
\begin{equation}\label{eq:radical}
 F_n(x)=F_{n_0}(x)\frac{1-x^n}{1-x^{n_0}}.
\end{equation}
\end{proposition}
\begin{proof}
For $|x|<1$, periodicity and inclusion--exclusion give
\[
 \frac{F_n(x)}{1-x^n}
 =\sum_{\substack{a\ge1\\(a,n)=1}}x^a
 =\sum_{d\mid n}\mu(d)\sum_{k\ge1}x^{dk}
 =\sum_{d\mid n}\mu(d)\frac{x^d}{1-x^d}.
\]
Both sides are rational, so the identity holds in $\Q(x)$. The condition
$(a,n)=1$ depends only on $n_0$, proving \eqref{eq:radical}.
\end{proof}
The radical reduction and the squarefree case of~\eqref{eq:rational-F}
are proved in~\cite[Propositions~2.1 and 2.17, respectively]{CMNT25}.
The general case of~\eqref{eq:rational-F} follows from the radical reduction.
The additional factors for nonsquarefree $n$ are precisely those in
$(1-x^n)/(1-x^{n_0})$, so we work with squarefree indices below.

Let $v_m=\zeta_m/(1-\zeta_m)$. The importance of
this vector in the study of Fekete polynomials
comes from identity~\eqref{eq:rational-F}.
Indeed, when $(m,n)=1$, evaluating this identity
at $\zeta_m$ gives
\[
 \frac{F_n(\zeta_m)}{1-\zeta_m^n}
 =\prod_{p\mid n}(1-[p])v_m.
\]
Since $1-\zeta_m^n\ne0$, determining whether
$\Phi_m$ divides $F_n$ amounts to determining
whether the operator $\prod_{p\mid n}(1-[p])$
annihilates $v_m$. This naturally leads us to the determination of
the character support of $v_m$.

Before stating the theorem, we recall the following fundamental result on $L$-functions. For a Dirichlet character $\chi: (\Z/m)^{\times} \to \C^{\times}$, the $L$-function of $\chi$ is defined as 
\[ L( s, \chi)= \sum_{n=1}^{\infty} \frac{\chi(n)}{n^s}.\]
If $\chi$ is non-principal, then $L(s, \chi)$ has analytic continuation to the whole complex plane. Furthermore, we have the following non-vanishing theorem (see~\cite[p.~149]{Apostol76} or~\cite[Eq.~25.15.9]{DLMF}). 

\begin{theorem} \label{thm:L-nonzero}
If $\chi$ is a non-principal Dirichlet character, then $L(1, \chi) \neq 0.$
\end{theorem}
We are now ready to determine the exact character support of $v_m$.

\begin{theorem}\label{thm:v-support}
For $m\ge2$, the character support of
$v_m=\zeta_m/(1-\zeta_m)$ is
\begin{equation}\label{eq:v-support}
 \Sigma_{v_m}=\{\one\}\cup\wh U_m^-.
\end{equation}

Here  $\wh U_m^\pm=\{\chi:\chi(-1)=\pm1\}$ are the sets of even/odd characters. 
\end{theorem}

\begin{proof}
For $m=2$, the assertion is immediate since $v_2=-1/2$.
Assume henceforth that $m\ge3$. The identity
$[-1]v_m=-1-v_m$ implies that
$[-1](v_m+1/2)=-(v_m+1/2)$, so $v_m+1/2$ has only
odd character components. Moreover, averaging over
$U_m$ and pairing $a$ with $-a$ gives $e_\one v_m=-1/2$.
It follows that
$\{\one\}\subseteq\Sigma_{v_m}
\subseteq\{\one\}\cup\wh U_m^-$.

It remains to show that $e_\chi v_m\ne0$ for every
$\chi\in\wh U_m^-$. Using \eqref{eq:evaluation} and
character orthogonality, we obtain
\begin{align*}
 \rho_m(e_\chi v_m)
 &=\frac{1}{\varphi(m)}
 \sum_{a\in U_m}\overline{\chi(a)}
 \left(-\frac12+\frac{i}{2}\cot\frac{\pi a}{m}\right)\\
 &=\frac{i}{2\varphi(m)}
 \sum_{a=1}^{m-1}\overline{\chi(a)}
 \cot\frac{\pi a}{m},
\end{align*}
where we have used the identity
$\zeta_m^a/(1-\zeta_m^a)
=-1/2+(i/2)\cot(\pi a/m)$ and the fact that every
odd character is nonprincipal.

Since $\overline\chi$ is odd and its Dirichlet series
converges at $s=1$, grouping the terms into periods
and applying the classical partial-fraction expansion
of cotangent~\cite[Eq.~4.22.3]{DLMF} gives
\begin{align*}
 2L(1,\overline\chi)
 &=\lim_{N\to\infty}
 \sum_{a=1}^{m-1}\overline{\chi(a)}
 \sum_{k=-N}^{N-1}\frac{1}{km+a}\\
 &=\frac{\pi}{m}\sum_{a=1}^{m-1}
 \overline{\chi(a)}\cot\frac{\pi a}{m}.
\end{align*}
Consequently,
\begin{equation}\label{eq:L-cot}
 L(1,\overline\chi)
 =\frac{\pi}{2m}\sum_{a=1}^{m-1}
 \overline{\chi(a)}\cot\frac{\pi a}{m}.
\end{equation}
Substituting this into the expression for
$\rho_m(e_\chi v_m)$, we obtain
\begin{equation}\label{eq:v-L}
 \rho_m(e_\chi v_m)
 =\frac{im}{\pi\varphi(m)}L(1,\overline\chi)\ne0,
\end{equation}
where the last property follows from  \thmref{thm:L-nonzero}. By \lemref{lem:evaluation},
we conclude that $e_\chi v_m\ne0$ for every
$\chi\in\wh U_m^-$. Hence
$\Sigma_{v_m}=\{\one\}\cup\wh U_m^-$, as required.
\end{proof}

\begin{remark}
For $m>2$, the $\Q$-linear independence of $\cot(\pi a/m)$,
with $a$ ranging over representatives of $U_m/\{\pm1\}$, is a special
case of Okada's theorem~\cite{Okada81}. Thus the conjugates of
$v_m+1/2=(i/2)\cot(\pi/m)$ span the anti-invariant subspace of
$\mathbb K_m$. The projections above have the same vanishing behavior
as the classical character coordinates of~\cite[Eq.~(3)]{Girstmair25}.
\end{remark}
We have the following immediate corollary. 
\begin{corollary}\label{cor:coprime}
Let $n>1$ be squarefree, $m>1$ and $(m,n)=1$. Then
\begin{equation}\label{eq:coprime}
 \Phi_m\mid F_n\quad\Longleftrightarrow\quad
 \wh U_m^-\subseteq\bigcup_{p\mid n}H_p.
\end{equation}
\end{corollary}
\begin{proof}
The denominator $1-\zeta_m^n$ is nonzero, and
\[
 \frac{F_n(\zeta_m)}{1-\zeta_m^n}=\prod_{p\mid n}(1-[p])v_m.
\]
Apply \lemref{lem:operator} and \thmref{thm:v-support}. The trivial
character belongs to every $H_p$, and $n>1$ has a prime divisor.
For $m=2$, the odd-character set is empty and the argument still applies.
\end{proof}
\begin{remark}
Recall that the $n$-th \emph{necklace polynomial} is defined by
\[
 M_n(x)=\frac{1}{n}\sum_{d\mid n}\mu(n/d)x^d;
\]
see~\cite{Hyde22}. When $n>1$ is squarefree and $(m,n)=1$, we have
$nM_n(\zeta_m)=\mu(n)\prod_{p\mid n}(1-[p])\zeta_m$, so
$\Phi_m\mid M_n$ if and only if
$\Sigma_{\zeta_m}\subseteq\bigcup_{p\mid n}H_p$ by \lemref{lem:operator}.
For comparison, the character components of $\zeta_m$ are determined by
Gauss sums, which can vanish; its support consists of the characters
whose conductors are divisible by every prime power $\ell^a\Vert m$ with
$a\ge 2$ (see~\cite[Proposition~3.1]{Hyde22}). For the Fekete vector
$v_m$, the odd character components are determined by the special values
$L(1,\chi)$, which are always nonzero. This explains the main difference
between the cyclotomic divisibility criteria for necklace polynomials
and Fekete polynomials.
\end{remark}

We provide some concrete examples for Corollary ~\ref{cor:coprime}.

\begin{example}
Consider the modulus $m=8$. We have
$U_8=\{1,3,5,7\}=\langle 3\rangle\times\langle 5\rangle
\simeq C_2\times C_2$. Since $-1\equiv3\cdot5\pmod8$,
the four characters of $U_8$ are given by
\[
\begin{array}{c|rrr|c}
 \chi & \chi(3)&\chi(5)&\chi(-1)&\text{Parity}\\
 \hline
 \one  &  1 &  1 &  1 & \text{even}\\
 \chi_1&  1 & -1 & -1 & \text{odd}\\
 \chi_2& -1 &  1 & -1 & \text{odd}\\
 \chi_3& -1 & -1 &  1 & \text{even}
\end{array}
\]
By \thmref{thm:v-support}, we have
$\Sigma_{v_8}=\{\one,\chi_1,\chi_2\}$.
On the other hand, the characters of conductor $8$
are precisely $\chi_1$ and $\chi_3$. Hence, by
\cite[Proposition~3.1]{Hyde22},
$\Sigma_{\zeta_8}=\{\chi_1,\chi_3\}$.
In particular, the supports of $v_8$ and $\zeta_8$
are different.

Now take $n=15=3\cdot5$. Since $\chi_1(3)=1$ and
$\chi_2(5)=1$, we have
$\wh U_8^-\subseteq H_3\cup H_5$.
Therefore, \corref{cor:coprime} gives $\Phi_8\mid F_{15}$.
However, $\chi_3(3)=\chi_3(5)=-1$, so
$\chi_3\notin H_3\cup H_5$. Consequently,
$\Sigma_{\zeta_8}\nsubseteq H_3\cup H_5$,
and hence $\Phi_8\nmid M_{15}$.
\end{example}

\begin{example}
Keep $m=8$ and take $n=21=3\cdot7$. Using the notation
of the preceding example, we have
$\chi_2(3)=\chi_2(7)=-1$. Thus
$\chi_2\notin H_3\cup H_7$, which implies
$\wh U_8^-\nsubseteq H_3\cup H_7$.
By \corref{cor:coprime}, we obtain $\Phi_8\nmid F_{21}$.

In contrast, since $\chi_1(3)=1$ and $\chi_3(7)=1$,
we have $\Sigma_{\zeta_8}\subseteq H_3\cup H_7$,
and hence $\Phi_8\mid M_{21}$.
These examples illustrate how the difference between
the character supports of $v_m$ and $\zeta_m$ leads
to different cyclotomic divisibility criteria for
Fekete and classical necklace polynomials.
\end{example}

\subsection{Coefficient symmetry and signed divisor pairings}
In ~\cite[Lemma~2.15]{N26} and ~\cite{CMNT25},  the authors use a coefficient symmetry of the set of divisors of $n$ and derive a sufficient condition for $\Phi_m$ to be a factor of the Fekete polynomial $F_n$. In the case where $\gcd(m,n)=1$, we will show below that this condition is also necessary. In other words, we show that ~\cite{CMNT25} gives all cyclotomic factors for $F_n.$ We start this discussion with the following proposition.

\begin{proposition}\label{prop:sparse}
Let $n>1$ be squarefree, $m>1$, and $(m,n)=1$. For $r\in U_m$ set
\[
 b_{m,n}(r)=\sum_{\substack{d\mid n\\d\equiv r\ (m)}}\mu(d),
 \quad A_{m,n}=\prod_{p\mid n}(1-[p])\in\Z[U_m].
\]
The following conditions are equivalent:
\begin{enumerate}
\item $\Phi_m\mid F_n$;
\item $(1-[-1])A_{m,n}=0$ in $\Z[U_m]$;
\item $b_{m,n}(r)=b_{m,n}(-r)$ for every $r\in U_m$.
\end{enumerate}
\end{proposition}
\begin{proof}
For each character $\chi\in\wh U_m$, extend $\chi$ linearly to a ring homomorphism $\chi:\C[U_m]\to\C$ by setting $\chi(\sum_{a\in U_m}c_a[a])=\sum_{a\in U_m}c_a\chi(a)$. By the definition of $A_{m,n}$, we have
\[
 \chi\bigl((1-[-1])A_{m,n}\bigr)
 =(1-\chi(-1))\prod_{p\mid n}(1-\chi(p)).
\]
If $\chi$ is even, then $\chi(-1)=1$, so this expression vanishes automatically. If $\chi$ is odd, then $\chi(-1)=-1$, and the expression vanishes if and only if $\chi(p)=1$ for some prime divisor $p$ of $n$. Consequently, by \corref{cor:coprime},
\[
 \Phi_m\mid F_n
 \quad\Longleftrightarrow\quad
 \chi\bigl((1-[-1])A_{m,n}\bigr)=0
 \quad\text{for every }\chi\in\wh U_m.
\]

Now, for any element $B=\sum_{r\in U_m}c_r[r]\in\C[U_m]$, Fourier inversion on $U_m$ gives
\[
 c_r=\frac{1}{\varphi(m)}
 \sum_{\chi\in\wh U_m}\chi(B)\overline{\chi(r)}.
\]
In particular, $B=0$ if and only if $\chi(B)=0$ for every $\chi\in\wh U_m$. Applying this to $B=(1-[-1])A_{m,n}$ and using the preceding equivalence proves that (i) and (ii) are equivalent.

To prove the equivalence of (ii) and (iii), expand the product defining $A_{m,n}$ and group the divisors of $n$ according to their residue classes modulo $m$. Since $n$ is squarefree and $(m,n)=1$, we obtain $A_{m,n}=\sum_{d\mid n}\mu(d)[d]=\sum_{r\in U_m}b_{m,n}(r)[r]$. Multiplication by $[-1]$ sends $[r]$ to $[-r]$, and hence
\begin{align*}
 (1-[-1])A_{m,n}
 &=\sum_{r\in U_m}b_{m,n}(r)([r]-[-r])\\
 &=\sum_{r\in U_m}
 \bigl(b_{m,n}(r)-b_{m,n}(-r)\bigr)[r],
\end{align*}
where the second equality follows by replacing $r$ with $-r$ in the terms involving $[-r]$. Since the elements $[r]$, $r\in U_m$, form a $\Z$-basis of $\Z[U_m]$, this expression vanishes if and only if $b_{m,n}(r)=b_{m,n}(-r)$ for every $r\in U_m$. This proves the equivalence of (ii) and (iii), completing the proof.
\end{proof}

For $m>2$, no unit satisfies $r=-r$, so the symmetry in (iii) is
equivalent to $A_{m,n}\in(1+[-1])\Z[U_m]$, the ideal appearing
in~\cite{N26}. When $m=2$, all prime divisors of $n$ have class $1$
and $A_{2,n}=0$; this case therefore causes no exception.

Combining \propref{prop:sparse} with the pairing description
in~\cite[Proposition~2.22]{N26} gives the following exact criterion.
\begin{corollary}\label{cor:signed-pairing}
Let $n>1$ be squarefree, $m>1$, and $(m,n)=1$. Then $\Phi_m\mid F_n$
if and only if the divisors of $n$ can be partitioned into pairs
$\{a,b\}$ satisfying
\[
 \mu(a)a+\mu(b)b\equiv0\pmod m.
\]
\end{corollary}
\begin{proof}
First we deal with the case $m>2$. A pair satisfying the congruence has either opposite
Möbius signs and equal residues, or equal signs and opposite residues.
Therefore, its contribution to $A_{m,n}$ is  invariant under $[-1]$.
We conclude that a partition into such pairs gives the symmetry in
\propref{prop:sparse}.

Conversely, suppose that $b_{m,n}(r)=b_{m,n}(-r)$ for every unit $r$.
Within each residue class, first pair divisors of opposite Möbius
signs as far as possible. The remaining divisors in that class all
have the same sign, and their signed count is $b_{m,n}(r)$.
The classes $r$ and $-r$ therefore have equal numbers of remaining
divisors with the same sign; pair them across these two classes.
Since no unit is its own negative when $m>2$, this pairs all divisors
and gives the required congruence.

For the case $m=2$, divisibility follows from \corref{cor:coprime}. Every
divisor of $n$ is odd, and there are $2^{\omega(n)}$ of them, an even
number, so any partition into pairs satisfies the congruence.
\end{proof}
We have two remarks about the case $\gcd(m,n)=1.$
\begin{remark}
Under the hypotheses of \corref{cor:signed-pairing}, cyclotomic
divisibility, coefficient symmetry, signed-divisor pairing and residue
equidistribution are equivalent; the last equivalence follows from
\thmref{thm:main-uniform}.
\end{remark}
\Needspace{11\baselineskip}
\begin{remark}\label{rem:coprimality-essential}
The coprimality assumption in \corref{cor:signed-pairing} is important.
For squarefree $n>1$, any divisor pairing satisfying the stated
congruence gives
\[
 0\equiv\sum_{d\mid n}\mu(d)d
 =\prod_{p\mid n}(1-p)=\mu(n)\varphi(n)\pmod m.
\]
Thus $m\mid\varphi(n)$, since $\mu(n)\in\{1,-1\}$. The indices in
\thmref{thm:main-counter} satisfy $\Phi_{63}\mid F_n$ but
$7\nmid\varphi(n)$, so they admit no such
pairing. Thus, without coprimality, cyclotomic divisibility need not imply
a signed-divisor pairing, even for odd squarefree indices. 
\end{remark}

\section{The general divisibility criterion}\label{sec:lowering}

In this section, we generalize the calculations done in the
previous section to the case where $\gcd(m,n)>1$. The main
difficulty is that, for a prime $p\mid\gcd(m,n)$, the residue
class of $p$ is not a unit modulo $m$. Consequently, the map
$\zeta_m\mapsto\zeta_m^p$ does not define a Galois automorphism
of $\Q(\zeta_m)$, and the operator formulation used in the
coprime case no longer applies directly. To deal with this issue, we will use some generalized Fekete vectors. Let us explain the motivation for these vectors. 

Suppose that $m\nmid n$.  We define $g=(m,n)$ and $d=n/g$.
Since $n$ is squarefree, we have $(g,d)=1$ and $(d,m)=1$.
Every divisor of $n$ can therefore be written uniquely
as $ab$, where $a\mid g$ and $b\mid d$. Evaluating
\eqref{eq:rational-F} at $\zeta_m$ gives
\[
 \frac{F_n(\zeta_m)}{1-\zeta_m^n}
 =\sum_{b\mid d}\mu(b)[b]
   \left(\sum_{a\mid g}\mu(a)
   \frac{\zeta_m^a}{1-\zeta_m^a}\right).
\]
Since $\zeta_m^a=\zeta_{m/a}$ for $a\mid g$, this
naturally leads us to introduce the vector which we will call a generalized Fekete vector
\[
 W_{m,g}=\sum_{a\mid g}\mu(a)v_{m/a}.
\]
We thus obtain
\[
 \frac{F_n(\zeta_m)}{1-\zeta_m^n}
 =\prod_{q\mid d}(1-[q])W_{m,g}.
\]
In particular, $W_{m,g}$ incorporates the contributions
of the prime divisors common to $m$ and $n$, while the
remaining primes act through Galois operators. We remark that when
$g=1$, we recover $W_{m,1}=v_m$.

Following the strategy executed in the previous section, we will compute the character support of $W_{m,g}$. In turn,  we will derive the divisibility conditions in the general case. 
\subsection{Conductor and projection from a subfield}
For $\chi\in\wh U_m$, let $c_\chi$ be its conductor. For $d\mid m$, the character descends to $U_d$ if and only if
$c_\chi\mid d$. In that case, write $\chi_d$ for the character on $U_d$. This follows by decomposing
characters over the prime-power factors of $m$. Write $v_p(t)$ for the
exponent of $p$ in $t$.

The reduction map $U_m\to U_d$ is surjective by the Chinese remainder theorem.
For $d\ge2$, the identification $\zeta_d=\zeta_m^{m/d}$ gives
$\mathbb K_d\subseteq \mathbb K_m$ and $V_d\subseteq V_m$.  We first have the following lemma. 
\begin{lemma}\label{lem:subfield}
For $2\le d\mid m$ and $x\in V_d$,
\[
 e_\chi^{(m)}x=\begin{cases}e_{\chi_d}^{(d)}x,&c_\chi\mid d,\\0,&c_\chi\nmid d.\end{cases}
\]
\end{lemma}
\begin{proof}
The kernel $N$ of reduction acts trivially on $V_d$. In the idempotent
sum, group terms by cosets of $N$. They cancel if $\chi|_N$ is nontrivial;
otherwise use $\varphi(m)=|N|\varphi(d)$.
\end{proof}
For odd characters, the following ratio can also be deduced from the
Euler factors in~\cite[Eq.~(5)]{Girstmair25}, keeping the primitive
character and its conductor fixed; compare
\cite[Eq.~25.15.4]{DLMF}. We will give a different proof that works for all characters. 
\begin{lemma}\label{lem:lowering}
Let $p\mid m$ be prime, $k=m/p>1$, and $c_\chi\mid k$. Then in $V_m$,
\begin{equation}\label{eq:lowering}
 e_\chi^{(m)}v_m=
 \begin{cases}
 \displaystyle\frac{p-\chi_k(p)^{-1}}{p-1}\,e_{\chi_k}^{(k)}v_k,&p\nmid k,\\[3mm]
 e_{\chi_k}^{(k)}v_k,&p\mid k.
 \end{cases}
\end{equation}
\end{lemma}

\begin{proof}
Since $m=pk$, our choice of primitive roots of unity gives $\zeta_m^k=\zeta_p$. Summing geometric series and using the fact that $\sum_{j=0}^{p-1}\zeta_p^{jr}$ equals $p$ if $p\mid r$ and $0$ otherwise, we obtain
\begin{equation}\label{eq:trace}
 \sum_{j=0}^{p-1}\frac{z\zeta_p^j}{1-z\zeta_p^j}
 =\frac{pz^p}{1-z^p}.
\end{equation}
For $b\in U_k$, the lifts of $b$ modulo $m$ are given by $b+jk$, with $0\le j<p$. Since $\zeta_m^{b+jk}=\zeta_m^b\zeta_p^j$ and $(\zeta_m^b)^p=\zeta_k^b$, substituting $z=\zeta_m^b$ into \eqref{eq:trace} gives the sum of $\zeta_m^{b+jk}/(1-\zeta_m^{b+jk})$ over all lifts as $p\zeta_k^b/(1-\zeta_k^b)$.

If $p\mid k$, all lifts are units, and weighting by $\overline{\chi_k(b)}$, summing over $b\in U_k$, and using $\varphi(m)=p\varphi(k)$ gives the second formula. If $p\nmid k$, exactly one lift is not a unit, namely $pc$ with $c\equiv p^{-1}b\pmod k$. Removing this term, weighting by $\overline{\chi_k(b)}$, and summing over $b\in U_k$, we obtain the unnormalized sum
\[
 (p-\chi_k(p)^{-1})\sum_{b\in U_k}
 \overline{\chi_k(b)}\frac{\zeta_k^b}{1-\zeta_k^b}.
\]
Dividing by $\varphi(m)=(p-1)\varphi(k)$ and using \lemref{lem:subfield} gives the desired scalar identity. Since both vectors lie in the same character component, \lemref{lem:evaluation} yields the corresponding vector identity.
\end{proof}

\subsection{The support of $W_{m,g}$}
Let $g>1$ be a squarefree proper divisor of $m$. As before we define the following generalized Fekete vector 
\begin{equation}\label{eq:W}
 W_{m,g}=\sum_{a\mid g}\mu(a)v_{m/a}.
\end{equation}
We also define 
\[
 T_\chi=\{p\mid g:c_\chi\mid m/p\},\quad
 R_{p,\chi}=\begin{cases}1,&p^2\mid m,\\[1mm]
 \displaystyle\frac{p-1}{p-\chi_{m/p}(p)^{-1}},&p\Vert m,
 \end{cases}\quad(p\in T_\chi).
\]
We remark that the above definition makes sense: all denominators are nonzero since $|\chi_{m/p}(p)|=1<p$. We will now determine the precise character support for $W_{m,g}.$

    \begin{theorem}\label{thm:W-support}
    With this notation,
    \begin{equation}\label{eq:W-projection}
     e_\chi W_{m,g}=\prod_{p\in T_\chi}(1-R_{p,\chi})\,e_\chi v_m.
    \end{equation}
    Thus $\Sigma_{W_{m,g}}$ consists of the odd characters $\chi$ satisfying,
    for every prime $p\mid g$,
    \begin{equation}\label{eq:W-support}
     \begin{cases}
     v_p(c_\chi)=v_p(m),&p^2\mid m,\\
     p\mid c_\chi\ \text{or}\ (p\nmid c_\chi\ \text{and}\ \chi_{m/p}(p)\ne1),&p\Vert m.
     \end{cases}
    \end{equation}
    \end{theorem}
   \begin{proof}
If some prime divisor of $a\mid g$ lies outside $T_\chi$, then
$c_\chi\nmid m/a$ and \lemref{lem:subfield} gives $e_\chi v_{m/a}=0$.
Otherwise, squarefreeness of $a$ gives $c_\chi\mid m/a$ and $m/a\ge m/g>1$,
so \lemref{lem:subfield} and \lemref{lem:lowering} apply iteratively as we
remove the distinct prime divisors $p\mid a$ one by one. At the step
removing $p$ from an intermediate modulus $pd$ (with $c_\chi\mid d\mid m/p$),
we have $v_p(pd)=v_p(m)$ since the prime divisors of $a$ are distinct.
Moreover, if $p\Vert m$, then $(p,m/p)=1$ and hence $(p,d)=1$; because
$\chi_{m/p}$ descends to $\chi_d$ along the reduction map
$U_{m/p}\to U_d$, we have $\chi_d(p)=\chi_{m/p}(p)$. Thus the lowering
factor for $p$ is always $R_{p,\chi}$, independent of the order in which
the primes of $a$ are removed. Hence
\[
 e_\chi v_{m/a}=\left(\prod_{p\mid a}R_{p,\chi}\right)e_\chi v_m.
\]
Substituting in \eqref{eq:W} and expanding the product gives
\eqref{eq:W-projection}.

The identities $[-1]v_{m/a}=-1-v_{m/a}$ and $\sum_{a\mid g}\mu(a)=0$
give $[-1]W_{m,g}=-W_{m,g}$. Thus only odd characters can occur.
For every odd $\chi$, \thmref{thm:v-support} gives $e_\chi v_m\ne0$.
If $p^2\mid m$, the factor indexed by $p$ vanishes exactly when
$c_\chi\mid m/p$. If $p\Vert m$, it vanishes exactly when $p\nmid c_\chi$
and $\chi_{m/p}(p)=1$. These are precisely the exclusions in
\eqref{eq:W-support}.
\end{proof}

\subsection{Character supports of $W_{m, g}$ and applications}
Hyde's criterion for cyclotomic divisibility on classical necklace polynomials allows common
prime factors; see~\cite[Theorem~3.3]{Hyde22}. As explained in the previous section, for Fekete polynomials,
the relevant Fekete vector is $W_{m,g}$. Since the support of this vector is determined by Theorem ~\ref{thm:W-support}, we are now able to give the following necessary and sufficient condition for when $\Phi_m$ is a factor of $F_n.$
\begin{theorem}\label{thm:general-F}
Let $n>1$ be squarefree and $m>1$.
\begin{enumerate}
\item If $m\mid n$, then
\begin{equation}\label{eq:Ramanujan}
 F_n(\zeta_m)=\varphi(n/m)\mu(m)\ne0.
\end{equation}
\item If $m\nmid n$, we define $g=(m,n)$, $d=n/g$, and $W_{m,1}=v_m$. Then
\begin{equation}\label{eq:general-F}
 \Phi_m\mid F_n\quad\Longleftrightarrow\quad
 \Sigma_{W_{m,g}}\subseteq\bigcup_{q\mid d}H_q.
\end{equation}

\end{enumerate}
\end{theorem}
\begin{proof}
If $m\mid n$, the first statement is precisely the statement for Ramanujan sums (\cite{hardy1979introduction}).

If $m\nmid n$, then $g<m$, $(d,m)=1$, and $1-\zeta_m^a\ne0$ for
all $a\mid n$. We then have 
\begin{align}\label{eq:general-operator}
 \frac{F_n(\zeta_m)}{1-\zeta_m^n}
 &=\sum_{b\mid g}\sum_{c\mid d}\mu(b)\mu(c)
          \frac{\zeta_m^{bc}}{1-\zeta_m^{bc}}\notag\\
 &=\prod_{q\mid d}(1-[q])W_{m,g}.
\end{align}
The result then follows from \lemref{lem:operator}.  
\end{proof}
\begin{remark}
For $d=1$, the union above is empty. Furthermore, \thmref{thm:v-support} deals with the case $g=1$. 
\end{remark}
Next, we translate the conditions described in \thmref{thm:general-F} to certain covering properties. To do so, we first introduce some notation.  For $m\nmid n$ and each prime $p\mid n$, define $K_p\le U_m$ by
\begin{equation}\label{eq:Kp}
 K_p=\begin{cases}
 \langle\bar p\rangle,&p\nmid m,\\
 \ker(U_m\to U_{m/p}),&p^2\mid m,\\
 \pi_p^{-1}(\langle\bar p\rangle),&p\Vert m,
 \end{cases}
\end{equation}
where $\pi_p:U_m\to U_{m/p}$ is reduction. In the last case $\bar p$
is a unit modulo $m/p$, and $m/p>1$, since otherwise $m=p\mid n$. We are now ready to state the following theorem. 
\begin{theorem}\label{cor:unified-cover}
For squarefree $n>1$ and $m>1$ with $m\nmid n$,
\begin{equation}\label{eq:unified-cover}
 \Phi_m\mid F_n\quad\Longleftrightarrow\quad
 \wh U_m^-\subseteq\bigcup_{p\mid n}K_p^\perp.
\end{equation}
\end{theorem}
\begin{proof}
For $(m,n)=1$ use \corref{cor:coprime}. Otherwise let $g=(m,n)>1$.
For $p\mid g$ with $p^2\mid m$, a character is trivial on $K_p$ exactly
when $c_\chi\mid m/p$. For $p\Vert m$, triviality on $K_p$ means that
it descends to $U_{m/p}$ and has value $1$ at $p$. Hence
\[
 \wh U_m^-\setminus\Sigma_{W_{m,g}}
 =\bigcup_{p\mid g}(K_p^\perp\cap\wh U_m^-).
\]
For $q\mid n/g$, $K_q^\perp=H_q$. Apply \thmref{thm:general-F}.
\end{proof}
We will demonstrate this by some examples. 
\begin{example}
For $n=6$, $m=8$, the support of $W_{8,2}$ consists of the odd character
with $\chi(3)=1$, $\chi(5)=-1$. It is covered by $H_3$, consistent with
$F_6=x\Phi_8$. For $n=2$, $m=4$, the operator product is empty and
$W_{4,2}=i/2\ne0$, so $\Phi_4\nmid F_2$.
\end{example}

\begin{example}\label{ex:mod32}
Take $m=32$ and $n=94=2\cdot47$. Here $g=2$ and
$W_{32,2}=v_{32}-v_{16}$. The kernel of $U_{32}\to U_{16}$ is
$K_2=\{1,17\}$. By \thmref{thm:W-support}, the support of $W_{32,2}$
consists of the odd characters that are nontrivial on $K_2$.
For each such character $\chi$, we have $\chi(17)=-1$ and
\[
 \chi(47)=\chi(-17)=\chi(-1)\chi(17)=1,
\]
because $47\equiv-17\pmod{32}$. Thus $H_{47}$ contains the support
of $W_{32,2}$, and \thmref{thm:general-F} gives $\Phi_{32}\mid F_{94}$.
\end{example}

\section{Odd indices with at most three prime factors}\label{sec:classifications}
For an odd prime $p$, the geometric sum
$F_p(x)=x(1-x^{p-1})/(1-x)$ gives $\Phi_m\mid F_p$ precisely when
$m\mid p-1$ for $m>1$. When $n$ is a product of two or three distinct
odd primes, we use \thmref{cor:unified-cover} to reduce the classification
to a covering by at most three subgroups of the character group.

\subsection{Coverings by at most three annihilators}\label{sec:covers}
For $m>2$ with $m\nmid n$, each prime divisor $p$ of $n$ contributes the odd
characters that are trivial on $K_p$. $\Phi_m\mid F_n$ when these
sets together contain every odd character of $U_m$. We first study
this covering problem for a finite abelian group $G$ with a fixed
element $j$ of order two, which will be $-1$ in the application.
Write
\[
 E=\{\chi\in\wh G:\chi(j)=-1\},\qquad
 E_A=E\cap A^\perp\quad(A\le G).
\]
An odd character belongs to $E_A$ precisely when it is trivial
on $A$. In particular, $E_A$ is empty if $j\in A$. A covering of $E$
is \emph{irredundant} if deleting any of its members leaves some
character uncovered. The following size bounds are the starting
point for the classification. For related subgroup-covering theorems
of Scorza and Greco, see~\cite[Propositions~2.3 and 2.4]{BFS97}.

\Needspace{9\baselineskip}
\begin{lemma}\label{lem:minimal-cover}
Suppose that $E=\bigcup_{i=1}^s E_{A_i}$ is an irredundant covering,
where $s\le3$. If $s=1$, then $A_1=\{1\}$. If $s=2$, both subgroups
have order $2$. If $s=3$, at least one subgroup has order $2$ and each
of the other two has order $2$ or $4$.
\end{lemma}
\begin{proof}
Characters of $G/A$ show that
\begin{equation}\label{eq:EA-size}
 |E_A|=\begin{cases}|E|/|A|,&j\notin A,\\0,&j\in A.\end{cases}
\end{equation}
Every member of an irredundant covering is nonempty. For $s=1$ the
claim follows at once. For $s=2$, neither subgroup is trivial, so
$1\le |A_1|^{-1}+|A_2|^{-1}\le1$. Both have order $2$, and the two
sets $E_{A_i}$ are disjoint.

Suppose $s=3$. If all three orders are at least $3$, the same estimate
forces all of them to equal $3$ and all three sets to be pairwise
disjoint. But $\langle A_1,A_2,A_3\rangle$ is then a $3$-group, so it
does not contain $j$. There is an odd character trivial on this group,
contradicting disjointness. Thus, say, $A_1=\langle a\rangle$ has order
$2$. Since $j\notin A_1$, the group $T=\langle a,j\rangle$ has order
$4$, and
\[
 R=E\setminus E_{A_1}=\{\chi:\chi(a)=\chi(j)=-1\}
\]
is a coset of $T^\perp$ of size $|G|/4$. The intersections
$R\cap E_{A_2}$ and $R\cap E_{A_3}$ cover $R$. Irredundancy makes
both nonempty and proper: an empty intersection makes its member
redundant, while an intersection equal to $R$ makes the other member
redundant. Each is a coset of a subgroup of $T^\perp$ of index at
least two, so each has size at most $|R|/2$. Covering $R$ forces
equality and disjointness.
Whenever $R\cap E_A\ne\varnothing$, character extension gives
\begin{equation}\label{eq:R-ratio}
 \frac{|R\cap E_A|}{|R|}=\frac{|A\cap T|}{|A|}.
\end{equation}
To see the ratio explicitly, choose one character in the intersection.
The intersection is then a coset of $\langle A,T\rangle^\perp$,
whereas $R$ is a coset of $T^\perp$. Their cardinalities have ratio
$|T|/|\langle A,T\rangle|=|A\cap T|/|A|$.
Every character in $R$ has kernel $\{1,aj\}$ on $T$. Thus
$A_i\cap T\subseteq\{1,aj\}$ for $i=2,3$, and \eqref{eq:R-ratio}
forces $|A_i|=2$ or $4$.
\end{proof}

\begin{corollary}\label{cor:two-cover}
For $a,b\in G$, the inclusion $E\subseteq H_a\cup H_b$ holds if and
only if $a=1$, or $b=1$, or $a^2=b^2=1$ and $ab=j$.
\end{corollary}
\begin{proof}
Only the irredundant two-member case needs consideration. The preceding
lemma gives two distinct subgroups of order $2$, generated by $a,b$.
The odd parts of their annihilators are disjoint, so $j\in\langle a,b\rangle$.
Neither subgroup contains $j$, hence $j=ab$. Conversely, an odd
character cannot take the value $-1$ on both $a$ and $b$ when $ab=j$.
\end{proof}

\begin{theorem}\label{thm:three-cover}
For $a,b,c\in G$, the inclusion $E\subseteq H_a\cup H_b\cup H_c$
holds if and only if, after permuting $a,b,c$, one of the following
conditions holds:
\begin{enumerate}
\item $a=1$;
\item $a^2=b^2=1$ and $ab=j$;
\item $a^2=b^2=c^2=1$ and $abc=1$;
\item $b^4=1$, $a=jb^2$, and $c=jb$ or $jb^{-1}$.
\end{enumerate}
\end{theorem}
\begin{proof}
A redundant covering reduces to the preceding corollary. Suppose the
covering is irredundant. By \lemref{lem:minimal-cover}, we may assume
$a$ has order $2$. Let $T$ and $R$ be as in the proof of that lemma. The intersections
$R\cap H_b$ and $R\cap H_c$ are complementary cosets of index-two
subgroups of $T^\perp$. These subgroups coincide: cosets of two distinct
index-two subgroups always intersect. Taking annihilators gives
\[
 \langle T,b\rangle=\langle T,c\rangle,\quad
 |\langle T,b\rangle|=8.
\]
The group $\langle T,b\rangle=\langle T,c\rangle$ contains $T$
with index two. Both $b$ and $c$ lie outside $T$, so $c=bt$ for some
$t\in T$. The cosets $R\cap H_b$ and $R\cap H_c$ are distinct precisely when
$\chi(t)=-1$ for $\chi\in R$. Since $t\in T$, this value is constant
on $R$. Hence $t=a$ or $j$.

If $b$ has order $2$, then so does $c$. The choice $c=bj$ would give a
two-member covering, contrary to irredundancy. Hence $c=ab$ and (iii)
holds. If $b$ has order $4$, the nonempty intersection $R\cap H_b$
forces $\langle b\rangle\cap T=\{1,aj\}$. Consequently $b^2=aj$,
so $a=jb^2$ and $c=jb$ or $ab=jb^{-1}$. This is (iv).

For sufficiency, (i) and (ii) are immediate. Under (iii), the three
values $\chi(a),\chi(b),\chi(c)$ belong to $\{1,-1\}$ and have
product $1$, so one is $1$. Under (iv), let us consider $z=\chi(b)$. If $z=1$,
then $\chi\in H_b$; if $z=-1$, then $\chi\in H_c$; and if
$z=\pm i$, then $\chi(a)=\chi(j)z^2=1$.
\end{proof}

The following lemma will be used later. 
\begin{lemma}\label{lem:small-common}
Let $p$ be an odd prime dividing $m$, with $m>p$. Then $K_p$ is not
trivial. If $|K_p|=2$, it contains $-1$. If $|K_p|=4$ and
$-1\notin K_p$, then $(m,p)=(20,5)$ or $(24,3)$.
\end{lemma}
\begin{proof}
Surjectivity of reduction on unit groups gives
\begin{equation}\label{eq:Kp-order}
 |K_p|=\begin{cases}
 p,&p^2\mid m,\\
 (p-1)\ord_{m/p}(p),&p\Vert m.
 \end{cases}
\end{equation}
The first case has odd order at least $3$. In the second, order $2$
requires $p=3$ and $p\equiv1\pmod{m/p}$. Since $m/p>1$, this gives
$m=6$, for which $K_p=U_m$. Order $4$ requires either $p=3$ and
$\ord_{m/p}(3)=2$, or $p=5$ and $\ord_{m/p}(5)=1$. In the first
case $m/p$ divides $8$ and is $4$ or $8$, giving $m=12,24$. In the
second $m/p$ divides $4$ and is $2$ or $4$, giving $m=10,20$.
For $m=10,12$, the group $K_p$ is again all of $U_m$.
\end{proof}

\subsection{The two-prime classification}
In this section, we give a proof for \thmref{thm:main-pq}. 

\begin{proof}
If $m\mid pq$, then by Equation \eqref{eq:Ramanujan} we know that $\Phi_m$ is not a factor of $F_n$. Suppose $m\nmid pq$. For $m=2$ the first
condition holds and the odd-character set is empty, so divisibility
follows. Assume $m>2$.

When $(m,pq)=1$, we can apply \corref{cor:coprime} and \corref{cor:two-cover}
with $j=-1$. More specifically, a one-member covering gives $p\equiv1$ or $q\equiv1$.
A two-member covering gives $p^2\equiv q^2\equiv1$ and $pq\equiv-1$,
equivalently $p+q\equiv pq+1\equiv0$. These are exactly the three
conditions in the theorem in the coprime case.

Suppose $(m,pq)>1$. Choose $s\in\{p,q\}$ dividing $m$, and let $t$
be the other prime. As $m\nmid pq$, we have $m>s$. By
\lemref{lem:small-common}, either $|K_s|\ge3$ or $|K_s|=2$ and
$-1\in K_s$. In the first case $|E_{K_s}|\le |E|/3$ by
\eqref{eq:EA-size}. In the second case $E_{K_s}$ is empty, since an
odd character takes the value $-1$ on $-1$. If $K_t$ is nontrivial,
it covers at most half of $E$, and hence
\[
 |E_{K_p}\cup E_{K_q}|
 \le |E_{K_s}|+|E_{K_t}|
 \le \frac{|E|}{3}+\frac{|E|}{2}
 < |E|.
\]
Consequently the covering requires $K_t=\{1\}$. If $t$ divided $m$,
then $m>t$ as well, and \lemref{lem:small-common} would make $K_t$
nontrivial. Thus $t\nmid m$, so $K_t=\langle\bar t\rangle$ and
$m\mid t-1$.
Because $s\mid m$, this gives $s\le m\le t-1$, and hence
$(s,t)=(q,p)$. We obtain $q\mid m$, $m\mid p-1$, and $m\ne q$.

Conversely, if $q\mid m$, $m\mid p-1$, and $m\ne q$, then
$p\equiv1\pmod m$, so $p\nmid m$. This gives $m\nmid pq$ because
$q\mid m$ and $m\ne q$. We may therefore apply $ \Phi_m\mid F_{pq}
 \quad\Longleftrightarrow\quad
 E=E_{K_p}\cup E_{K_q}$
and $K_p=\{1\}$ gives $E_{K_p}=E$.
The conditions $m\mid q-1$ and $m\mid pq+1$ each imply $(m,pq)=1$,
so in the common-prime case \eqref{eq:main-pq} reduces to its
second alternative.
\end{proof}

\begin{example}
For $n=3\cdot7$, the values $m>1$ for which $\Phi_m\mid F_n$
are $2,6$. For $n=3\cdot5$, they are $2,4,8$. The first example
includes $m=6$, which is not coprime to $n$, and excludes $m=3$.
\end{example}

\subsection{The three-prime classification}\label{sec:pqr}
\begin{proof}[Proof of \thmref{thm:main-pqr}]
If $m\mid n$, \eqref{eq:Ramanujan} rules out divisibility. If $m=2$,
condition (i) holds and $\Phi_2\mid F_n$ by \corref{cor:coprime}.
Assume $m>2$ and $m\nmid n$. If $(m,n)=1$, applying
\thmref{thm:three-cover} to the residues of $p,q,r$ in $U_m$ with
$j=-1$ gives exactly (i)--(iv).

Suppose $(m,n)>1$. Conditions (iii) and (iv) force all three primes
to be units modulo $m$. In (i), the prime congruent to $1$ gives a
one-member covering. In (ii), the two indicated primes are units
and their annihilators cover the odd characters by \corref{cor:two-cover}.
It remains to classify the coverings when (i) and (ii) both fail.

If divisibility holds, choose an irredundant subcover as in
\thmref{cor:unified-cover}. By \lemref{lem:minimal-cover} and
\lemref{lem:small-common}, any subcover with at most two members
can only use primes that are units modulo $m$. The criterion
in \corref{cor:two-cover} would then give (i) or (ii).
Hence all three members are needed. For a prime common to $m$ and $n$,
the corresponding subgroup has order two or four by
\lemref{lem:minimal-cover}. Its odd annihilator must be nonempty,
so \lemref{lem:small-common} forces order four and gives
$(m,p)=(20,5)$ or $(24,3)$ after permuting the primes. In either
case the other two primes are units modulo $m$.

For $m=20$, we have $U_{20}=\langle3\rangle\times\langle19\rangle$,
where the factors have orders $4,2$. The four odd characters satisfy
$\chi(3)=i^t$, $\chi(19)=-1$ for $t=0,1,2,3$. Their kernels are
\[
 \begin{array}{c|c}
 t&\ker\chi\\\hline
 0&\{1,3,7,9\}\\
 1,3&\{1,11\}\\
 2&\{1,9,13,17\}=K_5.
 \end{array}
\]
The annihilator of $K_5$ covers the character with $t=2$.
Since residue $1$ is excluded by (i), the characters with $t=1,3$
force one prime to have residue $11$. The character with $t=0$
then requires the other prime to have residue $3$, $7$, or $9$.
The pair $\{11,9\}$ gives (ii), leaving the two pairs in (v).

For $m=24$, all units have order at most $2$. The kernels of the four
odd characters are
\[
 \{1,7,13,19\},\quad\{1,5,13,17\},\quad\{1,5,7,11\},\quad
 \{1,11,17,19\}=K_3.
\]
The residue $23=-1$ belongs to none of these kernels. Label the
first three kernels $B_1,B_2,B_3$. Apart from $1$, their incidence is
\[
 \begin{array}{c|cccccc}
 u&5&7&13&11&17&19\\\hline
 \{i:u\in B_i\}&\{2,3\}&\{1,3\}&\{1,2\}&\{3\}&\{2\}&\{1\}.
 \end{array}
\]
A pair meeting all three kernels must contain two distinct elements
of $\{5,7,13\}$, or one of these elements together with the unit
belonging only to the missing kernel. Thus the complete list is
\[
 \{5,19\},\ \{7,17\},\ \{11,13\},\quad
 \{5,7\},\ \{5,13\},\ \{7,13\}.
\]
The first three pairs give (ii), leaving the three pairs in (vi).
The kernel lists also prove sufficiency in (v) and (vi).
\end{proof}

We provide here a concrete example. 
\begin{example}\label{ex:three-primes}
At $m=24$, the primes $5,7,11$ satisfy (iii), giving
$\Phi_{24}\mid F_{385}$. At $m=15$, the primes
$(p,q,r)=(11,17,13)$ satisfy (iv), since $q^4\equiv1$,
$p\equiv-q^2$, and $r\equiv-q\pmod{15}$, giving
$\Phi_{15}\mid F_{2431}$. In both examples (i) and (ii) fail, so
all three prime divisors are needed for the covering.
Cases (v) and (vi) give $\Phi_{20}\mid F_{165}$ and
$\Phi_{24}\mid F_{105}$, respectively.
\end{example}

\section{Equidistribution and its failure}\label{sec:equid}
For squarefree $n>1$ and $m>1$ with $m\nmid n$, we characterize
equidistribution by the conditions $\Phi_d\mid F_n$ for every
$d\mid m$ with $d\nmid n$. This gives the exact bound for odd
squarefree indices.

\subsection{The case $\gcd(m,n)=1$}
In this section, we show that when $\gcd(m,n)=1$, then cyclotomic divisibility is equivalent to the equidistribution property.

Let $n>1$ be squarefree, $m>1$, $m\nmid n$, and $g=(m,n)$. Define
\[
 R_{n,m}(x)=\sum_{a=0}^{m-1}C_{n,m}(a)x^a,\quad
 S_{m,g}(x)=\sum_{a\in S_{m,g}}x^a.
\]
Thus $R_{n,m}$ is the remainder of $F_n$ modulo $x^m-1$.
Using the admissible-residue polynomial of
\cite[Lemma~2.8]{CMNT25}, we obtain the following equivalence.
The proof follows the all-root vanishing argument in
\cite[Theorem~2.24]{CMNT25}, now for arbitrary squarefree $n$.
\begin{proposition}\label{prop:all-divisors}
The reduced residues modulo $n$ are equidistributed modulo $m$ if and
only if
\begin{equation}\label{eq:all-divisors}
 \Phi_d\mid F_n\quad\text{for every }d\mid m\text{ with }d\nmid n.
\end{equation}
\end{proposition}
\begin{proof}
Writing each admissible residue as $b+tg$, with $0\le b<g$,
$(b,g)=1$, and $0\le t<m/g$, gives
\begin{equation}\label{eq:S-values}
 S_{m,g}(\zeta_d)=
 \begin{cases}
 \displaystyle\frac{m}{g}\,\mu(d)\frac{\varphi(g)}{\varphi(d)},&d\mid g,\\[4pt]
 0,&d\mid m,\ d\nmid g.
 \end{cases}
\end{equation}
The sum over $t$ vanishes unless $d\mid g$. When $d\mid g$,
the remaining sum is a Ramanujan sum, and $g$ is squarefree.
The same calculation includes $g=1$, with $b=0$.
Put $c=\varphi(n)g/(m\varphi(g))$. For $d=1$, use
$F_n(1)=\varphi(n)$. For $d>1$ dividing $g$, apply
\eqref{eq:Ramanujan}. In both cases,
$R_{n,m}(\zeta_d)=\mu(d)\varphi(n)/\varphi(d)=cS_{m,g}(\zeta_d)$. For $d\mid m$, the conditions $d\nmid g$ and
$d\nmid n$ are equivalent. Hence \eqref{eq:all-divisors} is equivalent
to $R_{n,m}-cS_{m,g}$ vanishing at every $m$th root of unity. This
polynomial has degree less than $m$, so it vanishes identically.
That identity is precisely equidistribution.
\end{proof}

\begin{proposition}\label{prop:coprime-uniform}
If $n>1$ is squarefree and $(m,n)=1$, with $m>1$, then
$\Phi_m\mid F_n$ if and only if every residue class modulo $m$
contains exactly $\varphi(n)/m$ reduced residues modulo $n$.
\end{proposition}
\begin{proof}
Suppose $\Phi_m\mid F_n$. For any $d\mid m$ with $d>1$, an odd
character of $U_d$ inflates to an odd character of $U_m$. By
\corref{cor:coprime}, it is trivial at some prime dividing $n$.
The same criterion at modulus $d$ gives $\Phi_d\mid F_n$. This also
covers $d=2$, where there are no odd characters. Apply
\propref{prop:all-divisors}; the reverse implication follows from that
proposition as well.
\end{proof}

\subsection{The case  $\omega(n) \leq 3$}
\begin{proof}[Proof of \thmref{thm:main-uniform}]
The coprime case is \propref{prop:coprime-uniform}. It remains to treat
odd $n$ with at most three prime factors. Suppose $\Phi_m\mid F_n$;
the reverse implication follows from \propref{prop:all-divisors}.
We show that divisibility descends to each $d\mid m$ with $d\nmid n$.

For $n=p$, the geometric sum $F_p=x(1-x^{p-1})/(1-x)$ gives
$m\mid p-1$, which descends to $d$. For $n=pq$, every condition in
\thmref{thm:main-pq} descends to $d$, except possibly $d=q$ in its
second alternative. That divisor is excluded by $d\nmid n$.

For $n=pqr$, conditions (i)--(iv) of \thmref{thm:main-pqr} descend
directly to $d$. In case (v), the proper divisors of $20$ not dividing
$n$ are $2,4,10$. The prime $5$ is $1$ modulo $4$, and the prime
congruent to $11$ modulo $20$ is $1$ modulo $10$, giving all three.
In case (vi), the proper divisors of $24$ not dividing $n$ are
$2,4,6,8,12$. A pair of distinct elements of $\{5,7,13\}$ contains
$5$ or $13$, both $1$ modulo $4$ and $5$ modulo $8$. Together with
the prime $3$, that residue gives (ii) modulo $8$. Modulo $12$, the
pair $5,7$ gives (ii), and either pair containing $13$ gives (i).
The divisors $6,2$ follow by descent. Thus
\eqref{eq:all-divisors} holds in every case.
\end{proof}

\subsection{Failure of equidistribution}\label{sec:counter}
In this section, we show the failure of the equidistribution property for certain classes of Fekete polynomials. More precisely, we will give a proof for \thmref{thm:main-counter}. 
\begin{proof}
In $U_{63}\simeq U_9\times U_7\simeq C_6\times C_6$, let
$L=\{u:u^3=1\}\simeq C_3\times C_3$. Its four subgroups of order $3$
are
\begin{equation}\label{eq:four-lines}
 \begin{aligned}
 L_0&=\{1,22,43\}=K_3,&L_1&=\{1,4,16\}=K_a,\\
 L_2&=\{1,25,58\}=K_b,&L_3&=\{1,37,46\}=K_c.
 \end{aligned}
\end{equation}
Here $K_3$ is the kernel of $U_{63}\to U_{21}$, and the other groups
are generated by the given prime residues. For any character $\chi$
of $U_{63}$, its restriction to $L$ has image of order at most $3$;
its kernel therefore contains at least one of the four subgroups in
\eqref{eq:four-lines}. Thus the annihilators of $K_3,K_a,K_b,K_c$
cover all characters, in particular all odd characters. By
\thmref{cor:unified-cover}, $\Phi_{63}\mid F_n$.

On the other hand, $(63,n)=3$, so $|S_{63,3}|=42$. Since
$a,b,c\equiv4,4,2\pmod7$, respectively,
\[
 \varphi(n)=2(a-1)(b-1)(c-1)\not\equiv0\pmod7.
\]
Consequently $\varphi(n)/42$ is not an integer, ruling out
equidistribution. Each of $4,25,37$ is coprime to $63$. Dirichlet's
theorem on primes in arithmetic progressions therefore supplies
infinitely many choices in each residue class
\cite[Chapter~7]{Apostol76}. The three classes are distinct and do not
contain the primes $2$ or $3$, so $n$ is odd and squarefree.
\end{proof}

We now generalize the above argument to give a proof for \corref{cor:many-primes-counter}. 

\begin{proof}
The case $k=4$ is \thmref{thm:main-counter}. For $k>4$, fix one
index $N=3abc$ from that theorem. For a squarefree integer $M>1$,
we define $\widetilde F_M(x)=F_M(x)/(1-x^M)$. For a prime $\ell\nmid M$,
splitting the divisor sum in \eqref{eq:rational-F} gives the recurrence
of~\cite[Proposition~2.14]{CMNT25}:
\[
 \widetilde F_{M\ell}(x)
 =\widetilde F_M(x)-\widetilde F_M(x^\ell).
\]
Suppose that $(M,63)=3$ and $\Phi_{63}\mid F_M$. If $(\ell,63)=1$,
then $\zeta^\ell$ is primitive of order $63$ whenever $\zeta$ is.
The denominators $1-\zeta^M$ and $1-\zeta^{M\ell}$ are nonzero,
so the identity implies $\Phi_{63}\mid F_{M\ell}$,
as in~\cite[Corollary~2.15]{CMNT25}.

Starting with $M=N$, adjoin distinct primes $\ell>2$ with
$\ell\equiv2\pmod{63}$. This preserves oddness, squarefreeness,
and $(M,63)=3$. It also preserves $7\nmid\varphi(M)$, since
$\varphi(M\ell)=\varphi(M)(\ell-1)$ and $\ell-1\equiv1\pmod7$.
Thus $\varphi(M)/|S_{63,3}|=\varphi(M)/42$ is never an integer,
so equidistribution fails. Adjoining $k-4$ such primes gives
$\omega(M)=k$. Dirichlet's theorem supplies infinitely many
choices, and hence infinitely many resulting indices.
\end{proof}

The following certificate makes the failure of descent from modulus
$63$ to modulus $21$ explicit.
\begin{example}\label{ex:certificate}
Take $n=3\cdot37\cdot67\cdot151=1\,122\,987$ and
$B(x)=x+x^2+x^5+x^7+x^{10}+x^{11}$. Exact reduction gives
\begin{equation}\label{eq:certificate}
 F_n(x)\equiv16971S_{63,3}(x)+(1+x^{21}+x^{42})B(x)
 \pmod{x^{63}-1}.
\end{equation}
Here $\varphi(n)=712800$. The $18$ admissible classes in
$\{1,2,5,7,10,11\}+\{0,21,42\}$ have count $16972$; the other
$24$ admissible classes have count $16971$. All remaining counts are
zero. The certificate can be checked without constructing $F_n$:
\begin{equation}\label{eq:count-certificate}
 C_{n,63}(u)=\sum_{d\mid n}\mu(d)
 \#\{1\le k\le\lfloor(n-1)/d\rfloor:dk\equiv u\pmod{63}\}.
\end{equation}
For each of the $16$ divisors $d$, let us denote by $h=(d,63)$. The summand is zero
unless $h\mid u$. Otherwise, if $h \mid u$, we count the arithmetic progression
$k\equiv(d/h)^{-1}(u/h)\pmod{63/h}$ in the indicated interval.
This gives the displayed $63$ coefficients and proves
\eqref{eq:certificate} by integer arithmetic.

Both terms on the right of \eqref{eq:certificate} vanish at a primitive
$63$rd root, since
\[ S_{63,3}=(x+x^2)(1+x^3+\cdots+x^{60}) .\] 
At a primitive $21$st root,
the first term is zero while the second is $3B(\zeta_{21})\ne0$:
indeed, $\deg B=11<\varphi(21)=12$. Thus $\Phi_{21}\nmid F_n$: divisibility does not descend from
modulus $63$ to its divisor $21$, so \eqref{eq:all-divisors} fails.
\end{example}

\begin{remark}
Without the coprimality assumption, the restriction to odd $n$
in \thmref{thm:main-uniform} is necessary.
For $n=6$ and $m=8$, the factorization
$F_6=x+x^5=x\Phi_8$ is already contained
in~\cite[Example~2.5]{CMNT25}, whereas the counts on
$S_{8,2}=\{1,3,5,7\}$ are $1,0,1,0$. The four-prime family above
shows that failure also occurs within the odd squarefree setting.
\end{remark}

\appendix
\section{A rational function with even symmetry}\label{app:even}
In this appendix, we calculate the character support for the Fekete vector 
\[ u_m=\zeta_m/(1+\zeta_m^2)=\tfrac12\sec(2\pi/m). \] 
Here $m\ge2$  and $m\ne4$. 
We show here that this calculation can be done via certain $L$-values. We remark that this vector comes from the generalized necklace function introduced in \cite{N26}
\[ M_{n} \left(\frac{x}{x^2+1} \right) = \sum_{d \mid n}  \frac{x^d}{x^{2d}+1}\mu(n/d). \]

Let $\chi_4$ denote the nontrivial character modulo $4$.  We describe precisely  the support of $u_m$ in the following theorem. 
\begin{theorem}\label{thm:u-support}
The character support of $u_m$ is as follows:
\begin{enumerate}
\item If $4\nmid m$, then $\Sigma_{u_m}=\wh U_m^+$, the set of even characters.
\item If $m=4n$ with $n>1$ odd, identify $U_m=U_4\times U_n$. Then
$\Sigma_{u_m}=\{\chi_4\psi:\psi\in\wh U_n^-,\ \psi(2)\ne1\}$.
\item If $8\mid m$, then
$\Sigma_{u_m}=\{\chi\in\wh U_m^+:\chi(1+m/2)=-1\}$.
\end{enumerate}
\end{theorem}
\begin{proof}
Since $[-1]u_m=u_m$, only even characters occur. If $4\mid m$, the
unit $h=1+m/2$ sends $\zeta_m$ to $-\zeta_m$, hence $[h]u_m=-u_m$.
Thus $\chi(h)=-1$ is also necessary.

Suppose first that $m$ is odd and $\chi$ is even. The character
$\eta=\chi\chi_4$ modulo $4m$ is odd. Representatives for $U_{4m}$
are $m+4a$ and $3m+4a$, with $a\in U_m$. Using
$\cot(t+\pi/4)-\cot(t+3\pi/4)=2\sec(2t)$ gives
\[
 \sum_{b\in U_{4m}}\overline{\eta(b)}\cot\frac{\pi b}{4m}
 =4\overline{\chi(4)}\chi_4(m)\varphi(m)\rho_m(e_\chi u_m).
\]
The left side is nonzero by Equation \eqref{eq:L-cot} and
\thmref{thm:L-nonzero}. Therefore, every even character occurs. For $m=2n$ with $n>1$ odd, choose $2s\equiv1\pmod n$.
Then $\zeta_{2n}=-\zeta_n^s$ and $u_{2n}=-[s]u_n$, which preserves
support under $U_{2n}\simeq U_n$. For $m=2$, $u_2=-1/2$ directly.
This proves (i).

Next let $m=4n$ with $n>1$ odd, and choose $4s\equiv1\pmod n$.
For some $\varepsilon\in\{1,-1\}$,
\[
 \zeta_{4n}=\varepsilon i\zeta_n^s,\quad
 u_{4n}=\varepsilon i[s]z_n,\quad
 z_n=\frac{\zeta_n}{1-\zeta_n^2}=(1-[2])v_n.
\]
By \thmref{thm:v-support}, the support of $z_n$ consists exactly of
odd $\psi$ with $\psi(2)\ne1$. Multiplication by $1\otimes i$ is
invertible and sends the $\psi$-component of $V_n$ to the
$\chi_4\psi$-component of $V_{4n}$. This proves (ii).

Finally write $m=4t$, with $t$ even. Put $h=1+2t$ and $b=1-t$;
both are units, and $bh\equiv1+t\pmod m$. Let $\chi$ be even with
$\chi(h)=-1$. Since $t$ is even and every odd prime dividing $m$ also divides
$t$, translation by $t$ or $3t$ preserves the units modulo $m$. Since $r^{-1}\equiv r\pmod4$ for a unit $r$, we have
\[
 \chi(r-t)=\chi(r)\chi(b)\chi_4(r),\quad
 \chi(r-3t)=-\chi(r)\chi(b)\chi_4(r).
\]
Indeed, $1-tr$ is $b$ or $bh$ according as $r\equiv1$ or $-1\pmod4$;
the two cases are interchanged for $1-3tr$. The identity
\[
 2\sec\frac{2\pi a}{m}
 =\cot\frac{\pi(a+t)}m-\cot\frac{\pi(a+3t)}m
\]
and these changes of variables give
\[
 \sum_{a\in U_m}\overline{\chi(a)}\sec\frac{2\pi a}{m}
 =\overline{\chi(b)}\sum_{r\in U_m}
       \overline{\chi(r)\chi_4(r)}\cot\frac{\pi r}m.
\]
Since $\chi\chi_4$ is odd, the last sum is nonzero by
Equation \eqref{eq:L-cot} and \thmref{thm:L-nonzero}. Therefore
$\rho_m(e_\chi u_m)\ne0$, and (iii)
follows from the necessary conditions at the beginning of the proof.
\end{proof}

\Needspace{10\baselineskip}
For a squarefree integer $n>1$ and a rational function $f\in\Q(x)$, we define
$\NN_{n,f}(x)=\sum_{d\mid n}\mu(d)f(x^d)$. If $(m,n)=1$ and $f$
has no pole at primitive $m$th roots, then
\[
 \NN_{n,f}(\zeta_m)=\prod_{p\mid n}(1-[p])f(\zeta_m).
\]
Now take $f(x)=x/(1+x^2)$ and assume $m\ge2$, $m\ne4$, and
$(m,n)=1$, with $n>1$ squarefree as above. Then $\Phi_m$ divides
the numerator of $\NN_{n,f}$ in lowest terms if and only if
$\Sigma_{u_m}\subseteq\bigcup_{p\mid n}H_p$.
\thmref{thm:u-support} makes the criterion explicit, including the
conditions on the $2$-primary part of $m$.

\section*{Declaration of AI use}
We used ChatGPT to help develop code for computational checks and exploratory searches for counterexamples, and to proofread the manuscript. The mathematical results and proofs are our own. We take responsibility for the code, the interpretation of its output, the mathematical arguments, and the final manuscript.


\end{document}